%% file: main.tex
\documentclass[final,11pt]{article}
\usepackage{booktabs}
\usepackage{tabularx}
\input mac.tex

\usepackage{url}
\usepackage{tikz}
\usetikzlibrary{arrows.meta, positioning}
\usepackage{authblk}
\usepackage{nameref}

\title{Optimal Design and Adaptive Operation of Transportation Networks under Incomplete Information}

\author[1]{Lukai Li}
\author[1]{Mattia Solla}
\author[2]{Yueyue Fan}
\author[1]{Johannes O. Royset}

\affil[1]{Daniel J. Epstein Department of Industrial and Systems Engineering, University of Southern California}
\affil[2]{Department of Civil and Environmental Engineering, University of California, Davis}

\begin{document}

\maketitle

\noindent {\bf Abstract}. This paper studies a continuous network design problem that captures the coupling effects between long-term infrastructure investment decisions and real-time traffic management decisions under demand uncertainty. A key challenge arises from the fact that uncertain demand parameters cannot be fully observed, even after a scenario is realized. Consequently, real-time traffic management decisions must rely on limited information obtained from a finite set of traffic counting sensors. To address this challenge, we propose a novel partial-information framework that explicitly accounts for realistic information structures and their impact on traffic management policies. The resulting model is a two-stage, decision-dependent stochastic bilevel optimization problem with a lower level consisting of an equilibrium traffic assignment problem. We propose a gradient-sampling based descent algorithm to solve the problem and apply it to a regularized version of the original model, showing convergence to approximately stationary points under assumptions commonly satisfied in practice. Numerical experiments demonstrate the value of incorporating sensor information and adaptive real-time decisions, and the importance of look-ahead to real-time traffic management when optimizing capacity decisions.

\vspace{0.2cm}

\baselineskip=15pt

\section{Introduction}

In recent decades, traffic management systems with real-time adaptive capabilities have become increasingly more prevalent. Adaptive capabilities in a network such as toll pricing \cite{lawphongpanich2004mpec,chen2024optimal}, traffic signal control \cite{abdulhai2003reinforcement,huang2018adaptive}, and dynamic lane reversal \cite{hausknecht2011dynamic} should ideally rely on information about the traffic state and travel demand. However, global information about these parameters is not easily observable; typically only partial information such as speed and traffic counts obtained by road sensors is available. Control decisions regarding adaptive capabilities therefore become optimization problems under uncertainty. At the design stage, planners must determine infrastructure investments, such as capacity expansions, while anticipating the future operational benefits of adaptive traffic management systems and accounting for uncertainty in future travel demand and network conditions. In this paper, we model the combined capacity-design and real-time management problem as a two-stage stochastic optimization problem with a bilevel structure. This approach facilitates a systematic study of the value of information in coordinated design and real-time management of traffic networks.

Continuous network design problems have been extensively studied in the transportation literature \cite{davis1994exact,ban2006general,gairing2017complexity}. In the presence of uncertain traffic demand, \cite{hua2011robust} proposes an algorithm to compute capacity decisions that minimize the average total system travel time, while \cite{ukkusuri2007robust} develops a framework to obtain optimal capacity decisions under different risk preferences. In this article, we consider continuous network design {\em and} adaptive capabilities within the network through real-time traffic management decisions. Related notions of adaptivity appear in \cite{bertsimas2013robust,matthews2019designing}, which use adaptivity of the structure of the network to compute solutions that are robust to potential arc failures. While extensive research has examined either transportation network design or adaptive traffic management strategies separately, comparatively fewer studies have considered their joint optimization.

Our two-stage stochastic optimization problem introduces two innovative model concepts. The first concept is the conditional updating of the a priori probability distributions of origin-destination traffic demand based on counting sensor observations, which represents a partial resolution of uncertainty in contrast to full resolution commonly seen in the stochastic optimization (see, e.g., \cite{KingWallace.24} and \cite[Chapter 3]{primer}) and transportation network design \citep{liu2009two,huang2014integrated,MILLERHOOKS20121633,SANTOSO200596} literature. The problem of partial observability of the origin-destination demand has received much interest, especially in recent years, since information about traffic count and speed has been shown to provide good point and distributional estimates of the demand \cite{yang2018stochastic,yang2019estimating}. The work in \cite{pandey2020deep} uses sensor information at a limited number of locations in the network to develop a system for dynamic pricing of express lanes. The study in \cite{wang2022ctrl} computes adaptive toll prices with a reinforcement learning algorithm by using information about the delay on certain links. Partial information has been used especially in adaptive traffic signal control \cite{hassan2026comprehensive}. For example, the work in \cite{chu2019multi} studies a multi-agent reinforcement learning problem where the partial information comes from limited communication among agents; in \cite{goodall2013traffic, rafter2020augmenting}, the partial information comes from the connected vehicles fleet and this is used to model the movement of the flow across the network. However, all of these articles focus only on the real-time traffic management problem and, therefore, do not need to take into account the effect of planning decisions in the probability distribution of the observable signals.

The second innovative model concept couples these probability distributions to capacity-design decisions and thus results in a decision-dependent stochastic optimization problem. Since the early work in \cite{jonsbraaten1998class}, such models have been studied in a variety of contexts, including planning and operations of power systems \cite{wang2024application,dehghanian2026resilience}, portfolio optimization \cite{solak_efficient_2007}, and disaster resistance \cite{peeta_pre-disaster_2010}. The works in \cite{lejeune2025stochastic,dehghanian2026resilience} develop chance-constrained formulations for power systems \cite{lejeune2025stochastic} and medical evacuation \cite{dehghanian2026resilience} reliability with uncertainty depending linearly on the decision variables. Particularly in bilevel optimization, the work in \cite{zhan2018multistage} leverages a differentiable dependence of the probability of a finite number of scenarios to solve a multi-stage stochastic bilevel program for power generation investment planning, while \cite{lu2023bilevel} develops a descent algorithm to find equilibrium points for the performative prediction problem with decision-dependent continuous distributions.

The bilevel structure of continuous network design problems has motivated the development of a wide range of solution methods in the literature. The works in \cite{xu2009study,wu2024multi,wang2018optimizing} use heuristics like genetic algorithms \cite{xu2009study,wang2018optimizing}, ant colony \cite{wu2024multi}, and simulated annealing \cite{xu2009study} to obtain solutions. In \cite{waller2006linear}, the authors reformulate a continuous network design problem with a linear objective into a linear program, while \cite{ban2006general} reformulates a more general problem as a mathematical program with complementarity constraints. This paper more closely aligns with the approach in \cite{meng2001equivalent,wang2022globally,lu2023bilevel}, which attempts to directly compute descent directions for the bilevel problem by considering the value of the equilibrium flow as a function of the capacity variables.

The integration of capacity decisions, sensor-based information structures, and adaptive real-time traffic management leads to a novel two-stage stochastic bilevel optimization problem with decision-dependent probabilities, which constitutes the main contribution of this article. To the best of our knowledge, this is the first continuous network design framework that explicitly incorporates future adaptive operational decisions based on partial sensor information into the planning process. Beyond introducing a model formulation of the two-stage stochastic optimization problem, the paper provides a justification for the proposed information structure, compares the resulting framework with alternative planning approaches, and develops an implementable solution method for the resulting optimization problem. In particular, we show how the problem can be reformulated through a regularized hyper-objective approach and solved using tools from nonsmooth optimization.

The paper is organized as follows. We discuss the model development in Section \ref{sec:model}. Section \ref{sec:algorithm} presents a solution algorithm and its rigorous justification. Section \ref{sec:experiments} contains numerical results that demonstrate the effectiveness of our approach.

\section{Model Formulations}\label{sec:model}

We study a capacity-design and real-time management problem with uncertain origin-destination demand. Design decisions are made before sensor observations, while real-time management decisions take place after the observations. Sensor observations only partially resolve the uncertainty about origin-destination demand because they only cover a subset of links in the network. The design decisions may represent capacity expansion, proportioning of dedicated lanes (e.g., HOV lanes), and fixed toll pricing. Possible real-time decisions include adaptive toll pricing, dynamic lane reversal, ramp metering, and related traffic control strategies. We adopt the perspective of the planner, and seek an optimal design under the assumption that the network will be controlled adaptively in the future based on real-time traffic that is partially observed through sensors. 

Throughout the paper, a graph $(V, E)$ models the traffic network and $O\subset V\times V$ its set of origin-destination (OD) pairs. The forward star at node $i$ is $FS(i) = \{j\,|\,(i,j)\in E\}$, representing the set of nodes that can be reached directly from node i. Similarly, the reverse star at node $j$ is $RS(j) = \{i\,|\,(i,j)\in E\}$, representing the set of nodes with links entering node j. The OD demand is uncertain and modeled by $m$ scenarios $D = \{d^1, \dots, d^m\}$, where each $d\in D$ is a vector $(d_{st}, (s,t)\in O)$ of demand for all OD pairs in a scenario. The probability of a demand vector $d\in D$ is $\alpha_d$, which is known and inelastic.

The (OD-specific) link flow vector is 
\[
w = \big(w_{ijst}, ~(i,j) \in E, (s,t) \in O\big)\in \reals^p,
\]
where $w_{ijst}$ represents the flow on link $(i,j)$ attributed to OD pair $(s,t)$. Given a demand vector $d\in D$, the set $W_d$ contains all feasible link flows, i.e., 
\begin{equation}\label{eq:feasible}
    \begin{aligned}
    W_d = \bigg\{w \geq 0 \; \bigg| \;         
        &\sum_{i\in RS(j)}w_{ijst} = \sum_{i\in FS(j)}w_{jist} \quad \forall j\neq s, ~j\neq t, ~ (s,t)\in O, \\
        &\sum_{j\in FS(s)} w_{sjst} = d_{st} \quad \forall (s,t)\in O, ~~~~\sum_{i\in RS(t)} w_{itst} = d_{st} \quad \forall (s,t)\in O \bigg\}.
        \end{aligned}
\end{equation}
A subset of links $E_o \subset E$ is equipped with counting sensors. The aggregated flow through those links is recorded as the vector $\xi=(\xi_{ij}, (i,j)\in E_o)$, i.e., 
\[
\xi_{ij} = \sum_{(s,t) \in O} w_{ijst}
\]
when the flow in the network is given by $w$. We denote by $\Xi$ the set of all possible sensor observations. We account for sensor errors by rounding the possible values in $\Xi$. 

A vector $x$ models capacity decisions and $X\subset \reals^{n_1}$ is its feasible set. It is associated with an initial cost function $f_0:\reals^{n_1}\to \reals$, i.e., $f_0(x)$ is the initial cost of making capacity decisions $x$. A vector $y$ represents real-time decisions constrained to the set $Y\subset \reals^{n_2}$. The capacity decisions and the real-time decisions result in a system cost modeled by the function $f:\reals^p\times\reals^{n_1}\times\reals^{n_2}\to \reals$ such that $f(w,x,y)$ is the system cost (for example, total travel time) under decisions $(x,y)$ and the resulting flow $w\in W_d$. Our goal is to find the decisions that minimize the initial cost plus the expected system cost across all possible scenarios $d\in D$.

Given demand $d\in D$ and decisions $x$ and $y$, we assume that the network flow settles according to some traffic assignment model abstractly represented by $U\hspace{-0.07cm}E_d(x,y)$, the set of all flows that satisfy an appropriate condition. That is,  
\begin{equation}\label{eqn:eq}
    w \in U\hspace{-0.07cm}E_d(x,y)
\end{equation}
is a flow vector $w\in W_d$ in the network produced by demand $d$ and decisions $x$ and $y$. A particular choice for $U\hspace{-0.07cm}E_d(x,y)$, and in fact the focus below, is specified by the (regularized) Wardrop equilibrium model \cite{wardrop1952road}. Then, one has 
\begin{equation}\label{eqn:wardrop}
    U\hspace{-0.07cm}E_d(x,y) = \argmin_{w \in W_d} \sum_{(i,j)\in E} \int_0^{z_{ij}} g_{ij}(\gamma,x,y)\text{d}\gamma +\ \beta\sum_{(i,j)\in E}\sum_{(s,t)\in O}(w_{ijst})^2, 
    \end{equation}
where the function $g_{ij}:\reals \times \reals^{n_1}\times\reals^{n_2} \to (0,\infty)$ models the travel time along link $(i,j)\in E$ and $\beta\geq 0$ is a regularization parameter, which could be zero. Here, and throughout, we use the shorthand notation 
\[
z_{ij} = \sum_{(s,t) \in O} w_{ijst}
\]
for the aggregated link flow on $(i,j)\in E$, which appears as the upper integration limit in \eqref{eqn:wardrop}.

\begin{figure}[htpb]
    \centering
    \begin{tikzpicture}[
    node distance=1.0cm,
    box/.style={draw, rectangle, rounded corners, align=center, minimum width=2.5cm, minimum height=1cm},
    arrow/.style={->, thick}
]

\node[box, align=center] (plan) {Capacity\\ decision $x$};
\node[box, right=of plan, align=center] (eq1) {Realization $d$ (unobserved)\\ Sensor observation $\xi$};
\node[box, right=of eq1, align=center] (oper) {Real-time\\ decision $y$};
\node[box, right=of oper, align=center] (flow) {System performance\\ evaluation};

\draw[arrow] (plan) -- (eq1);
\draw[arrow] (eq1) -- (oper);
\draw[arrow] (oper) -- (flow);

\end{tikzpicture}
    \caption{A capacity decision $x$ is taken before sensor observations $\xi$, while real-time decision $y$ can be adapted to $\xi$. The OD-demand scenario $d$ remains unobserved.}
    \label{fig:infoprocess}
\end{figure}
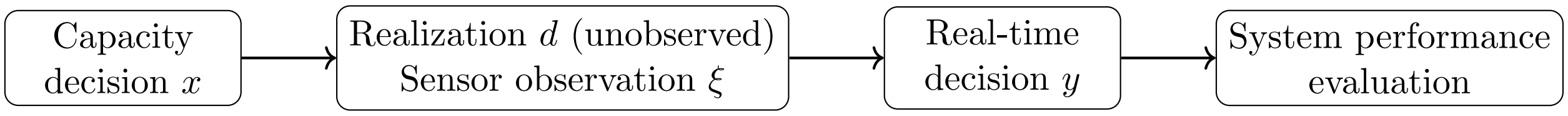

Figure \ref{fig:infoprocess} summarizes the decision and information process. At the moment of taking decision $x$, the only information known about the demand is the possible scenarios in $D$ and their respective probabilities $\alpha_d, d\in D$. After implementing $x$, a demand $d$ is realized, albeit not observed, and the sensors in the network capture a snapshot of the resulting traffic flow, producing an observation $\xi$. This observation triggers a real-time decision $y$, which may adapt to $\xi$. The resulting traffic flow $w$, which then depends on $d$, $x$, and $y$, is used to evaluate the performance of the system.

\medskip

\subsection{Model Details}

Before we formulate a model of the situation summarized in Figure \ref{fig:infoprocess}, let us first construct the following three benchmark models for the purpose of comparison. 

We start with an idealized setting. Suppose that the demand scenario $d$ is actually observed, which then resolves all uncertainty and the real-time decision can be adapted to $d$. This represents a {\em hypothetical} situation. We refer to the following formulation as the \textit{full information model}:
\begin{equation}\label{eqn:twostage_ideal}\tag{FIM}
    \nnmin_{x \in X, y\in Y^m} ~f_0(x) + \sum_{d\in D} \alpha_d f(w_d,x, y_d) ~~ \text{ subject to } ~w_d \in U\hspace{-0.07cm}E_d(x,y_d) ~~~~\forall d\in D. 
\end{equation}
Here, $y = (y_d, d\in D) \in Y^m$ is a concatenation of $m$ real-time decision vectors $y_d\in Y$, one for each possible scenario $d$. This means that the full information model \ref{eqn:twostage_ideal} determines the capacity decision $x$ and contingencies for each of the possible demand scenarios before the demand scenario is realized. After observing the demand scenario, one would activate the pre-computed contingency corresponding to the observation and implement the resulting real-time decision $y_d$. In our setting, it is unrealistic to assume that the OD-demand scenario $d$ is observed in time for a real-time decision. Thus, \ref{eqn:twostage_ideal} remains conceptual and serves as a benchmark. 

We can circumvent the conceptual nature of \ref{eqn:twostage_ideal} by letting the real-time $y$-decision be the same regardless of the demand scenario. Thus, it is immaterial that we fail to observe the actual demand. This means that $y$ ceases to be a real-time decision, and this is less ideal. For example, if $y$ is the toll level, then the toll becomes fixed regardless of congestion. This results in the \textit{fixed toll model}:
\begin{equation}\label{eqn:twostage_fixed}\tag{FTM}
   \nnmin_{x \in X, y\in Y} ~f_0(x) + \sum_{d\in D} \alpha_d f(w_d,x, y) ~~ \text{ subject to } ~~w_d \in U\hspace{-0.07cm}E_d(x,y) ~~~~\forall d\in D,
\end{equation}
which is nearly identical to \ref{eqn:twostage_ideal} except that $y$ is not adapted to demand scenario $d$. 

 As an extreme choice, one might omit $y$ altogether, and this results in the baseline \textit{no toll model}:
\begin{equation}\label{eqn:baseline}\tag{NTM}
    \nnmin_{x \in X} ~f_0(x) + \sum_d \alpha_d f(w_d,x,0) ~~ \text{ subject to }~~ w_d \in U\hspace{-0.07cm}E_d(x,0) ~~~~\forall d\in D.
\end{equation}
Here, we assume that setting $y=0$ is equivalent to omitting $y$ in the definition of $f$ and $U\hspace{-0.07cm}E_d$. In the no toll model \ref{eqn:baseline}, we exclude the possibility of real-time decisions and focus on capacity decisions only. 

To align with the actual information and decision process from Figure \ref{fig:infoprocess} and adapt real-time decisions to sensor observations, we formulate a \textit{partial information model}. The word ``partial'' refers to the fact that decisions only rely on sensor observations and not the full resolution of OD demand as in \ref{eqn:twostage_ideal}. While aligned with the real-world situation, this setting introduces two model challenges. The probability of sensor observation $\xi\in \Xi$ depends on the capacity decision $x$ and we denote it by $p_\xi(x)$. The expected system cost is then given in terms of the probability distribution $(p_\xi(x), \xi\in \Xi)$, which produces a two-stage stochastic optimization problem with decision-dependent probabilities. The first modeling challenge is to determine these probabilities; see Subsection \ref{subsec:prob}.

Given the capacity decision $x$, a sensor observation $\xi$, and a corresponding adapted, real-time decision $y_\xi$, the system cost (to be averaged according to $p_\xi(x)$) remains uncertain; the sensor observations may not fully resolve the OD demand scenario $d$. Thus, we rely on the expected system cost, {\em conditioned} on $x$ and $\xi$:   
\[
Q(x,y_\xi,\xi) = \sum_{d\in D} q_{d\mid\xi}(x) f(w_{d},x,y_\xi), 
\]
where the flow $w_{d}\in U\hspace{-0.07cm}E_d(x,y_\xi)$. The sum over $d$ is weighted using the conditional probability of demand scenario $d$ given sensor observation $\xi$ and capacity decision $x$. The second modeling challenge is to determine these probabilities, which we denote by $q_{d\mid \xi}(x)$. We delay the discussion of the two modeling challenges to Subsection \ref{subsec:prob}. 

Combining these concepts, we reach the \textit{partial information model}: 
\begin{equation}\label{eqn:twostage}\tag{PIM}
    \nnmin_{x \in X,y\in Y^r} ~f_0(x) + \sum_{\xi\in \Xi} p_\xi(x) Q(x,y_\xi,\xi),
\end{equation}
where $y=(y_\xi, \xi\in \Xi)\in Y^r$ is the vector containing all the (potentially) different real-time decisions $y_\xi$ as they adapt to sensor observation $\xi$. Here, $r=|\Xi|$ is the number of possible sensor observations. The objective function in \ref{eqn:twostage} is the sum of the initial cost and the expected system cost, with the latter averaging across all possible sensor observations and all possible demand scenarios, given such observations. We need to average across all demand scenarios in the formula for $Q(x,y_\xi,\xi)$ because the flow remains unknown even after observing $\xi$ and thus the system cost function $f$ cannot be evaluated.

\subsection{Probabilistic Modeling}\label{subsec:prob}

The partial information model \ref{eqn:twostage} requires two (conditional) probability vectors $(p_\xi(x), \xi\in \Xi)$ and $(q_{d\mid \xi}(x), d\in D)$. Leveraging historical demand information and simulated data according to a traffic assignment model, we construct specific models for these probability vectors. However, we stress that \ref{eqn:twostage} is agnostic to {\em how} these probability vectors are constructed and several other approaches exist. 

Let $x\in X$ and $\xi\in \Xi$ be given capacity decisions and sensor observations. For each demand scenario $d\in D$, compute the link flows $w^d\in U\hspace{-0.07cm}E_d(x,0)$, assuming no real-time decision ($y = 0$), and compute the aggregated link flows at observed links:
\[
z_{ij}^d = \sum_{(s,t) \in O} w^d_{ijst}, ~~~(i,j) \in E_o. 
\]
In the experiments in Section \ref{sec:experiments}, we compute $w^d$ by solving a regularized Wardrop equilibrium as described in \eqref{eqn:wardrop} for a small $\beta>0$. 
This leads to the probability of observing $\xi$, i.e.,
\begin{equation*}
    \tilde{p}_\xi(x) = \sum_{d \in D} \alpha_{d} \bfone\big\{z^d_{ij} = \xi_{ij}, \forall (i,j) \in E_o \big\},
\end{equation*}
which merely sums up the probabilities of all demand scenarios whose flow produces the observation $\xi$. Here $\bfone\big\{C\} = 1$ if condition $C$ holds and is zero otherwise.

By Bayes theorem, whenever $\tilde{p}_\xi(x)>0$, the conditional probability of observing scenario $d$ given a decision $x$ and an observation $\xi$ is
\begin{equation*}
    \tilde{q}_{d\mid \xi}(x) = 
    \alpha_{d} \bfone\big\{z^{d}_{ij} = \xi_{ij}, \forall (i,j) \in E_o\big\} / \tilde{p}_\xi (x).
\end{equation*}
These probabilities rely on historical OD-demand distribution (through $\alpha_d$) and traffic modeling as represented by simulated data produced by $U\hspace{-0.07cm}E_d(x,0)$ for different capacity designs $x$. While easily interpreted, they cannot possibly cover all conceivable design decisions $x$ and they also have discontinuous behavior, which may cause difficulty for optimization algorithms. To address these issues, we construct approximations of $p_\xi$ and $q_{d\mid \xi}$ using kernel-based smoothing.

For a set of reference capacity decisions $\{x^1,\dots,x^{l}\}$, compute $\tilde{p}_\xi(x^{i})$ and $\tilde{q}_{d\mid \xi}(x^{i})$ for each $i\in \{1,\dots,l\}$, $d\in D$, and $\xi\in \Xi$. For an arbitrary $x\in X$, we define 
\begin{equation}\label{eqn:pxi}
    p_\xi(x) = \sum_{i=1}^l \tilde{p}_\xi(x^{i}) \frac{\exp(-\tfrac{1}{2h^2}||x-x^{i}||^2)}{\sum_{j=1}^l \exp(-\tfrac{1}{2h^2}||x-x^{j}||^2)}
\end{equation}
and
\begin{equation}\label{eqn:qdxi}
    q_{d\mid \xi}(x) = \sum_{i=1}^l \tilde{q}_{d\mid \xi}( x^{i}) \frac{\exp(-\tfrac{1}{2h^2}||x-x^{i}||^2)}{\sum_{j=1}^l \exp(-\tfrac{1}{2h^2}||x-x^{j}||^2)},
\end{equation}
where the parameter $h>0$ controls the degree of smoothing of the approximation. Higher $h$ results in ``smoother'' functions with many reference decisions affecting the probabilities computed at $x$.

\subsection{Illustrative Example: Value of Adaptive Tolls}\label{subsec:simpleexample}

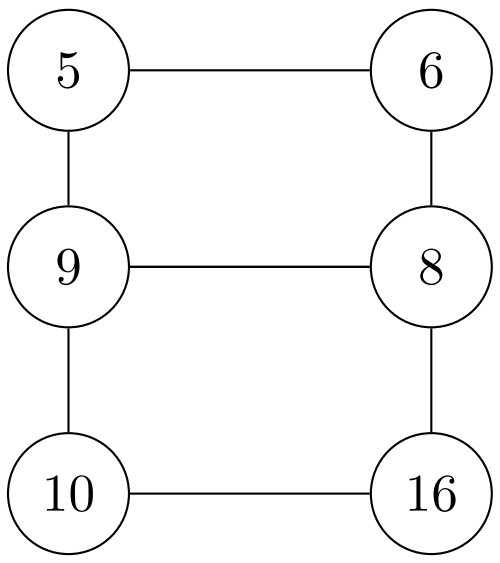
\begin{figure}[htbp]
    \centering
    \begin{tikzpicture}[
    vertex/.style={
        circle,
        draw,
        minimum size=8mm,
        inner sep=0pt,
        font=\small
    },
    arc/.style={
        -{Latex[length=2mm]},
        thick,
        shorten >=2pt,
        shorten <=2pt
    }
]

\node[vertex] (n5)  at (0,3.0)  {5};
\node[vertex] (n6)  at (2.4,3.0) {6};

\node[vertex] (n9)  at (0,1.7)  {9};
\node[vertex] (n8)  at (2.4,1.7) {8};

\node[vertex] (n10) at (0,0.2)  {10};
\node[vertex] (n16) at (2.4,0.2) {16};



\draw (n5) -- (n6) -- (n8) -- (n9) -- cycle;

\draw (n5) -- (n9);

\draw (n9) -- (n10);

\draw (n9) -- (n8) -- (n16) -- (n10) -- cycle;

\end{tikzpicture}
    \caption{Illustrative network with 6 nodes extracted from the Sioux Falls network. Each line represents two links, one in each direction.}
    \label{fig:toynetwork}
\end{figure}

For the purpose of illustrating the main ideas, we present a simple example that shows the importance of adaptive tolls and sensor observations. The network consists of nodes 5, 6, 8, 9, 10, and 16 from the Sioux Falls network (see Section \ref{sec:experiments} for more details), as shown in Figure \ref{fig:toynetwork}.
We consider two demand scenarios for OD pair $(9,8)$, one with high demand and one with low demand. There are no other OD pairs. We consider one decision $x\in[0.5,1]$ representing the capacity of link $(9,8)$ and one real-time decision $y\in [0,10]$ representing the toll on the same link. There is one counting sensor on link $(9,8)$ and it rounds flow to the nearest 500, i.e., the observed flow will be approximated to the nearest multiple of 500. We set the initial cost $f_0=0$ and consider a system cost $f$ given by the system travel time, that is,
\begin{equation}\label{eqn:TSTT}
    f(w,x,y) = \sum_{(i,j)\in E} \hat{g}_{ij}(z_{ij},x)z_{ij},
\end{equation}
where $z_{ij}=\sum_{(s,t)\in O} w_{ijst}$ and $\hat{g}_{ij}$ is the BPR cost function \citep{BPR1964}. Specifically, we let 
\begin{equation}\label{eqn:bpr}
    \hat{g}_{ij}(z_{ij},x)=  t^0_{ij}\left(1+\eta_{ij}\left(\frac{z_{ij}}{C_{ij}x_{ij}}\right)^{\beta_{ij}}\right),
\end{equation}
where $C_{ij}$ is the nominal capacity, $x_{ij}$ is the capacity multiplier when $(i,j)$ is expandable and is one otherwise. The other parameters are standard as specified in \cite{tntpdataset}.

To compare the performance of different models, we rely on the expected system travel time (ESTT) defined as follows for any capacity decision vector $x$ and any toll decision: 
\[
\text{ESTT} = \begin{cases}
\sum_{d\in D} \alpha_d f(w_d,x,y_d) & \text{ for \ref{eqn:twostage_ideal}, \ref{eqn:baseline}, \ref{eqn:twostage_fixed}}\\
\sum_{\xi\in \Xi} \tilde p_\xi(x) \sum_{d\in D} \tilde q_{d\mid\xi}(x) f(w_{d},x,y_\xi) & \text{ for \ref{eqn:twostage}},
\end{cases}
\]
where the vector of tolls $y_d$ is necessarily zero for the no-toll model \ref{eqn:baseline} and constant for the fixed-toll model \ref{eqn:twostage_fixed}, i.e., $y_d=y_{d'}$ for all $d,d'\in D$. The toll decision in \ref{eqn:twostage} adapts to sensor observations, which necessitates the slightly different formula for ESTT in that case, leveraging the conditional probabilities $\tilde p_\xi(x)$ and $\tilde q_{d\mid\xi}(x)$ from Subsection~\ref{subsec:prob}. Regardless, the flows $w_d \in U\hspace{-0.07cm}E_d(x,y_d)$ and $w_d \in U\hspace{-0.07cm}E_d(x,y_\xi)$ in the calculation of ESTT use \eqref{eqn:wardrop} with $g_{ij}(z_{ij},x,y)=VOT\cdot\hat{g}_{ij}(z_{ij},x)+y_{ij}$, the toll-enhanced BPR cost function, and $\beta = 0.0001$.

{\bf Case 1.} We set the demand in the low scenario to 500 and its probability to $\alpha_1=0.99$, and the demand in the high scenario to 8900 and its probability to $\alpha_2=0.01$. Table \ref{tab:example1} reports the optimized decisions according to the no toll model \ref{eqn:baseline}, the fixed toll model \ref{eqn:twostage_fixed}, the full information model \ref{eqn:twostage_ideal}, and the partial information model \ref{eqn:twostage}.

\begin{table}[ht]
    \centering
    \begin{tabular}{c c c c c c}
    \hline
        Model & $x$ & $y_1$ & $y_2$ & ESTT & Max Congestion \\
    \hline
        NTM & 1.0 & - & - & 5985  & 1.04 \\
        FTM & 1.0 & 0.5 & 0.5 & 5976 & 1.01 \\
        FIM & 1.0 & 0.0 & 5.3 & 5936 & 0.73 \\
        PIM & 1.0 & 0.0 & 5.3 & 5936 & 0.73 \\
        \hline
    \end{tabular}
    \caption{Case 1 (demand $d_1=500$, $d_2=8900$): Expected system travel time (ESTT), maximum congestion, and optimal solution comparison across different models.}
    \label{tab:example1}
\end{table}

Table \ref{tab:example1} compares the performance of different tolling strategies in terms of ESTT (column 5) and maximum network congestion (column 6), measured as the maximum flow-to-capacity ratio in all links in the network across all scenarios. A fixed toll can improve both ESTT and the max congestion, but the most significant gains come from adaptive toll models \ref{eqn:twostage_ideal} and \ref{eqn:twostage}, especially for the congestion. The first columns of the table show the values of $x$ and $y$ in the two scenarios for all the models. Naturally, \ref{eqn:twostage_fixed} assigns the same toll to both scenarios (0.5) as it is unable to adapt to sensor observations. Since the sensor observations give full information about the demand scenario (indeed, the observed flow is 500 in scenario 1 and 5000 in scenario 2) in this case \ref{eqn:twostage} is able to replicate the performance of the non-implementable \ref{eqn:twostage_ideal}.

\begin{table}[ht]
    \centering
    \begin{tabular}{c c c c c c}
    \hline
        Model & $x$ & $y_1$ & $y_2$ & ESTT & Max Congestion \\
    \hline
        NTM & 1.0 & - & - & 93732  & 1.04 \\
        FTM & 1.0 & 4.6 & 4.6 & 90437 & 0.78 \\
        FIM & 1.0 & 4.5 & 5.5 & 90397 & 0.73 \\
        PIM & 1.0 & 4.6 & 4.6 & 90437 & 0.78 \\
        \hline
    \end{tabular}
    \caption{Case 2 (demand $d_1=7900$, $d_2=8900$): Expected system travel time, maximum congestion, and optimal solution comparison across different models.}
    \label{tab:example2}
\end{table}

{\bf Case 2.} We adjust the low demand scenario to 7900 and the scenario probabilities to $\alpha_1=0.7$ and $\alpha_2=0.3$, so the two scenarios are more similar. In this case, the sensor observations are 5000 for both demand scenarios. Therefore, \ref{eqn:twostage} fails to gain any information after an observation. Thus, \ref{eqn:twostage} can only recover the \ref{eqn:twostage_fixed} solution as seen in Table \ref{tab:example2}. \ref{eqn:twostage_ideal} relies on unobserved information and thus remains not implementable. Note that partial information yields smaller performance gains in Case 2 than in Case 1. The reason is that the available sensor observations do not provide enough information to reliably differentiate between the two highly similar demand scenarios in Case 2. This phenomenon is consistently observed in the experiments presented in Section \ref{sec:experiments}. The results indicate that the value of partial information depends critically on sensor placement; when sensors are located at sufficiently ``informative'' locations, real-time decisions based on partial information can perform nearly as well as those based on full information. In Table \ref{tab:example2}, the $x$-decisions achieved by solving the various models are identical due to the simplicity of the example. Section \ref{sec:experiments} discusses more interesting cases.

\section{Algorithm}\label{sec:algorithm}

In this section, we develop an algorithm for \ref{eqn:twostage} based on the \textit{hyper-objective} approach to bilevel optimization (\cite{dempe2002foundations}, \cite{solla2026optimistic}), which then also solves \ref{eqn:baseline}, \ref{eqn:twostage_fixed}, and \ref{eqn:twostage_ideal} after minor adjustments. Bilevel problems are in general hard to solve due to their hierarchical nature. Descent algorithms based on the hyper-objective approach can provide, under some appropriate regularity assumptions, stationarity guarantees for the obtained solutions, and for this reason they have long been used in bilevel problems arising in transportation applications (see, e.g., \cite{migdalas1995bilevel}). Additionally, Algorithm GSBO proposed in this paper handles the nonsmoothness in \ref{eqn:twostage} directly by using techniques from nonconvex nonsmooth optimization as recently developed in \cite{solla2026optimistic}. We omit the details about the adjustments needed to solve \ref{eqn:baseline}, \ref{eqn:twostage_fixed}, and \ref{eqn:twostage_ideal} as they are mostly straightforward. For simplicity, we restrict our attention to a specific traffic assignment process \eqref{eqn:eq} and assume that it is given by a Wardrop equilibrium as in \eqref{eqn:wardrop}. Other optimization-based traffic assignment processes can be handled similarly. 

For each $\xi\in \Xi$, suppose that the solution mapping in \eqref{eqn:wardrop} is single-valued. Under this assumption, the equilibrium flow can be viewed as an implicit function of the capacity and operational decisions, allowing a one-level reformulation of \ref{eqn:twostage} whose objective is commonly referred to as the hyper-objective of the problem. The main idea of the hyper-objective approach is therefore to replace the original bilevel problem with direct minimization of the hyper-objective function, see, e.g., \cite[Chapter 6]{dempe2002foundations}.

To minimize the hyper-objective, we employ a gradient sampling method. Gradient sampling algorithms are designed for locally Lipschitz optimization problems and avoid evaluating gradients at nondifferentiable points by instead sampling gradients at nearby randomly generated points. Thus, we do not need to assume that the hyper-objective is continuously differentiable (smooth), which is typically not the case in the present setting, and instead only need it to be locally Lipschitz and smooth almost everywhere. In particular, Algorithm GSBO below implements the method proposed in \cite{solla2026optimistic}, which extends the sequential gradient sampling framework of \cite{curtis2012sequential} to bilevel optimization problems.

We state now the general assumptions that will be used for the remainder of the section.

\begin{assumption}\text{}\label{ass:main}
    \begin{enumerate}[(i)]
        \item There exist locally Lipschitz functions $c_1:\reals^{n_1}\to \reals^{l_1}$ and $c_2:\reals^{n_2}\to \reals^{l_2}$ such that $X=\{x\in \reals^{n_1}\mid c_1(x)\leq 0\}$ and $Y=\{y\in \reals^{n_2}\mid c_2(y)\leq 0\}$.
        \item $f_0$ is locally Lipschitz and smooth almost everywhere; $p_\xi$, $q_{d\mid\xi}$ and $f$ are smooth.
        \item For all $(i,j)\in E$, $g_{ij}$ is smooth and for all $x\in X$, $y\in Y$, $g_{ij}(\cdot,x,y)$ is nondecreasing.
    \end{enumerate}
\end{assumption}

The first assumption can support essentially all practically occurring constraints on $x$ and $y$, and in particular it does not require convexity of the feasible sets $X$ and $Y$ for capacity design and real-time decisions, respectively. The probability functions as given in \eqref{eqn:pxi} and \eqref{eqn:qdxi} satisfy the second assumption. Likewise, many common choices of $f$ such as expected system travel time, total emissions, and total system delay also satisfy the second assumption. The third assumption is satisfied by most typical edge-cost functions like affine cost, BPR cost, and Greenshields-type travel-time cost.

It is well known that, in general, the solution of a multi-commodity traffic-assignment problem may not be unique, even under Assumption \ref{ass:main}, see \cite[Section 4.3]{aashtiani1979multi}. We therefore rely on a positive $\beta$ in \eqref{eqn:wardrop} and this enables the application of the hyper-objective framework. For $\beta>0$ and $d\in D$, we define
\begin{equation}\label{eqn:regw}
    w_{d,\beta}(x,y) \in U\hspace{-0.07cm}E_d(x,y) 
\end{equation}
and this defines a single-valued mapping $w_{d,\beta}$ since the feasible set and objective function in $U\hspace{-0.07cm}E_d(x,y)$ from \eqref{eqn:wardrop} are convex and strongly convex, respectively. Together with this regularization, we relax the upper-level constraints in \ref{eqn:twostage} and obtain the regularized hyper-objective $F_{\beta}$ and the associated penalty function $\Phi_{\beta,\rho}$, given by
\begin{equation}\label{for:reghyperobj}
\begin{aligned}
    &F_{\beta}(x,y) = f_0(x) + \sum_{\xi\in \Xi}p_\xi(x)\sum_{d\in D}q_{d\mid \xi}(x)f(w_{d,\beta}(x,y_\xi),x,y_\xi), \\
    \Phi_{\beta,\rho}&(x,y) = \rho F_{\beta}(x,y)  +\sum_{i=1}^{l_1}\max\{0,c_{1i}(x)\} + \sum_{\xi \in \Xi}\sum_{j=1}^{l_2}\max\{0,c_{2j}(y_\xi)\}
    \end{aligned}
\end{equation}
for some penalty parameter $\rho>0$. The \textit{regularized problem} associated with \ref{eqn:twostage} is then given by
\begin{equation}\label{prob:reg}
    \nnmin_{x,y} ~\Phi_{\beta,\rho}(x,y).
\end{equation}
The next proposition describes the attractive properties of $F_{\beta}$ from an algorithmic perspective. 

\begin{proposition}\label{prop:smoothness}{\rm (properties of $F_{\beta}$.)}
Suppose that Assumption \ref{ass:main} holds and let $\beta,\rho>0$. Then, for every $d\in D$, $w_{d,\beta}$ is locally Lipschitz and smooth almost everywhere and, at the points where it is smooth, its Jacobian $\nabla w_{d,\beta}(x,y)$ is given by
\begin{equation}\label{for:jacobian}
    \begin{pmatrix}\nabla w_{d,\beta}(x,y) \\ \nabla \lambda_{d,\beta}(x,y) \end{pmatrix} = \begin{pmatrix}
        \nabla^2_{w} g_\beta(w,x,y) & A^\top \\
        A & 0
    \end{pmatrix}^{-1}\begin{pmatrix}
        \nabla_{x,y}\nabla_w g_\beta(w,x,y) \\
        0
    \end{pmatrix},
\end{equation}
where $w=w_{d,\beta}(x,y)$, $\lambda_{d,\beta}$ represents multipliers associated with \eqref{prob:reg} and $A$ is a full row rank matrix obtained from the Jacobian of the active constraints by removing linearly dependent rows. 
In particular, this implies that $F_{\beta,\rho}$ is locally Lipschitz and smooth almost everywhere.
\end{proposition}
\textit{Proof.} \ Since the feasible set of \eqref{eqn:regw} is a polyhedron and is independent of $x$ and $y$, and $g_\beta$ is twice smooth and strongly convex in $w$, the proposition follows from classical results in implicit function theory (see \cite[Theorem 2]{ralph1995directional} and \cite[Corollary 3.2.4]{198367}). \hfill $\square$

\medskip

From Proposition \ref{prop:smoothness}, we can compute the gradient of $F_{\beta}$ for almost every $(x,y)$ by applying the chain rule and using the formula in \eqref{for:jacobian}.

We apply the same concept of constrained stationarity for the regularized hyper-objective as in \cite{curtis2012sequential}. Given $(x,y)$, we consider the problem of finding a direction that minimizes a local model $\Psi_{\beta,\rho}$:
\begin{equation}\label{prob:sqp}
\begin{aligned}
    \nnmin_{d\in \reals^{n_1+rn_2}}\  \Psi_{\beta,\rho}(d;x,y) = \ &\rho \sup_{(x',y')\in \ball ((x,y),\epsilon)} \lset F_{\beta}(x,y)+\langle \nabla F_{\beta}(x',y'),d\rangle \rset \\
    & +\sum_{i=1}^{l_1}\sup_{(x',y')\in \ball ((x,y),\epsilon)}\max\{0,c_{1i}(x)+\langle \nabla c_{1i}(x'),d_x\rangle\} \\
    &+ \sum_{\xi \in \Xi}\sum_{j=1}^{l_2}\sup_{(x',y')\in \ball ((x,y),\epsilon)}\max\{0,c_{2j}(y_\xi)+\langle \nabla c_{2j}(y'_\xi),d_{y_\xi}\rangle\} + \frac{1}{2}|d|^2.
\end{aligned}
\end{equation}

The objective function in \eqref{prob:sqp} defines a local model of $\Phi_{\beta,\rho}$ based on gradients at every point in a neighborhood of $(x,y)$ of radius $\epsilon$ as denoted by $\ball ((x,y),\epsilon)$. Note that every supremum in the definition of $\Psi_{\beta,\rho}$ is independent of each other, and the maximum can be achieved at different points in the neighborhood for each one.

Associated to a point $(x,y)$ and a direction $d$, we define the measure of stationarity 
\begin{equation*}
    \Delta \Psi_{\beta,\rho}(d;x,y) = \Phi_{\beta,\rho}(x,y)-\Psi_{\beta,\rho}(d;x,y),
\end{equation*}
which is always nonnegative if $d$ is a solution of \eqref{prob:sqp}. For $\epsilon>0$ and $\eta>0$, we say that 

\begin{quote}
$(x,y)$ is an $(\epsilon,\eta)$-stationary point of $\Phi_{\beta,\rho}$ if, for a solution $d$ of \eqref{prob:sqp}, $\Delta \Psi_{\beta,\rho}(d;x,y)\leq \eta$.
\end{quote}

In the following algorithm, the supremum over all points in the neighborhood $\ball ((x,y),\epsilon)$ is replaced by the supremum over a finite subset of sampled points. Given finite sets $S_1, S_2,\dots,S_{l_1+rl_2+1}\subset \ball((x,y),\epsilon)$, we use the notation $\Psi_{\beta,\rho}(d;x,y,S)$, where $S=\{S_i\}_{i=1}^{l_1+rl_2+1}$ to indicate that the supremum in $\Psi_{\beta,\rho}$ is being taken over the sets in $S$ instead of the full neighborhood of $(x,y)$. Note that, if $\Delta \Psi_{\beta,\rho}(d;x,y,S)\leq \eta$ for some set $S$ of samples, then $(x,y)$ is $(\epsilon,\eta)$-stationary. With this, we are in a position to state the algorithm.

\begin{algorithm}[ht]
    \caption*{{\bf Algorithm GSBO}}\label{alg:main}
    \begin{algorithmic}
        \Require $x^0\in \reals^{n_1}$, $y_\xi^0\in \reals^{n_2}$ for all $\xi\in \Xi$, $\beta>0$, $\epsilon>0$, $\rho>0$, $\eta>0$, $\delta,\gamma\in (0,1)$, $N_{sam}\geq n_1+rn_2+1$. Set $\hat{x}^0=(x^0,y_{\xi_1}^0,\dots,y_{\xi_r}^0)$.
        \For {$\nu\in \nats$}
        \State Sample $N_{sam}$ points independently and uniformly in $\ball(\hat{x}^\nu,\epsilon)$ for $1+l_1+rl_2$ times, denote the samples by $\{\hat{x}^{\nu,i}\}_{i=1}^{N_{sam}}$, $\{\hat{x}_k^{\nu,i}\}_{i=1}^{N_{sam}}$ for $k=1,\dots,l_1+rl_2$.
        \State Set $S^\nu=\{S_k\}_{k=1}^{l_1+rl_2+1}$, where $$S_1=\{\hat{x}^{\nu,i}\}_{i=1}^{N_{sam}},$$ $$S_{k+1}=\big\{\hat{x}_k^{\nu,i}\big\}_{i=1}^{N_{sam}} \text{ for } k=1,\dots,l_1+rl_2.$$
        \State Compute $d^\nu$ by minimizing $\Psi_{\beta,\rho}(d;x^\nu, y^\nu, S^\nu)$ over all $d\in \reals^{n_1+rn_2}$.
        \If{$\Delta \Psi_{\beta,\rho}(d^\nu;\hat{x}^\nu,S^\nu)\leq \eta$} 
        \State STOP.
        \EndIf
        \State Compute 
        \begin{equation*}
        \begin{aligned}
            t_\nu = \max\big\{t\mid \Phi_{\beta,\rho}(\hat{x}^\nu+td^\nu) < \Phi_{\beta,\rho}(\hat{x}^\nu)-&\delta t \Delta \Psi_{\beta,\rho}(d^\nu;\hat{x}^\nu,S^\nu),\\
    &t\in \{1,\gamma, \gamma^2,...\} \big\}.
        \end{aligned}
        \end{equation*}
        \State Set $\hat{x}^{\nu+1}=\hat{x}^\nu+t_\nu d^\nu$.
        \EndFor
    \end{algorithmic}
\end{algorithm}

Algorithm GSBO finds a descent direction for $\Phi_{\beta,\rho}$ using the local model in \eqref{prob:sqp}. To achieve that, it generates sets of samples $S_k$ and then computes the gradient of the regularized hyper-objective $\nabla F_{\beta}(x^{\nu,i},y^{\nu,i})$ at every point in $\hat{x}^{\nu,i}\in S_1$. Note that this step requires solving \eqref{eqn:regw} and solving the system of equations in \eqref{for:jacobian}. Then, if the descent predicted by $\Delta \Psi_{\beta,\rho}(d^\nu;\hat{x}^\nu,S^\nu)$ is sufficiently small, the algorithm stops. Otherwise, an Armijo step is used to compute the next iterate.

Algorithm GSBO terminates with probability 1, as shown in the next Theorem.
\begin{theorem}
    Suppose that Assumption \ref{ass:main} holds. Then, with probability 1, Algorithm GSBO stops in a finite number of iterations and the last iterate is $(\epsilon,\eta)$-stationary for $\Phi_{\beta,\rho}$. 
\end{theorem}
\textit{Proof.} \ We have that $\Phi_{\beta,\rho}$ is locally Lipschitz and smooth almost everywhere by Proposition \ref{prop:smoothness}. With this, the result follows by an application of \cite[Theorem 3.3]{curtis2012sequential}.\hfill $\square$

\medskip

It is possible to iteratively update $\beta$, $\rho$, $\epsilon$, and $\eta$ in Algorithm GSBO so that they all approach 0. In that case, we have that under some additional assumptions the sequence of iterates of the algorithm converges to a point that is Clarke stationary for \ref{eqn:twostage} in the hyper-objective sense. The interested reader is referred to \cite{curtis2012sequential} and \cite{solla2026optimistic} for more details about this extension of Algorithm GSBO. We do not make use of this in the experiments since we observe that appropriate values of these parameters provide feasible solutions and satisfactory local minimizers of \ref{eqn:twostage} in most cases.

We conclude the section with a brief discussion on some computational aspects of Algorithm GSBO. At each iteration, most of the computation time is spent solving the regularized Wardrop equilibrium problem in \eqref{eqn:regw} and computing the Jacobian $\nabla w_{d,\beta}$, which requires solving the system of equations in \eqref{for:jacobian}. Both of these problems can be solved efficiently for moderately sized networks thanks to the Frank-Wolfe algorithm and sparse linear algebra techniques, respectively. However, since the theory recommends $N_{sam}$ to be greater than the dimension of $\hat{x}$, every iteration requires solving \eqref{eqn:regw} and computing the Jacobian at least $mr(n_1+rn_2+1)$ times. 
In particular, as the number $r$ of possible sensor observations grows, the computational effort needed in Algorithm GSBO grows quadratically. This can be a significant limitation on the scalability of this algorithm to solve \ref{eqn:twostage}. However, most of the operations are parallelizable, both across samples $\hat{x}^{\nu,i}$ and across demand scenarios and sensor observations, which could reduce the time needed to run Algorithm GSBO for large networks.

\section{Experiments}\label{sec:experiments}

\begin{figure}[htbp]
    \centering
    \begin{tikzpicture}[
    vertex/.style={
        circle,
        draw,
        minimum size=5mm,
        inner sep=0pt,
        font=\tiny
    },
    arc/.style={
        -{Latex[length=2mm]},
        thick,
        shorten >=2pt,
        shorten <=2pt
    }
]

\node[vertex] (n1)  at (-4.0,4.0)  {1};
\node[vertex] (n2)  at (2.0,4.0)  {2};
\node[vertex] (n3)  at (-4.0,3.0)  {3};
\node[vertex] (n4)  at (-2.0,3.0)  {4};

\node[vertex] (n5)  at (0,3.0)  {5};
\node[vertex] (n6)  at (2.0,3.0) {6};

\node[vertex] (n7)  at (4.0,3.0)  {7};

\node[vertex] (n9)  at (0,2.0)  {9};
\node[vertex] (n8)  at (2.0,2.0) {8};

\node[vertex] (n10) at (0,1.0)  {10};
\node[vertex] (n16) at (2.0,1.0) {16};

\node[vertex] (n11)  at (-2.0,1.0)  {11};
\node[vertex] (n12)  at (-4.0,1.0)  {12};
\node[vertex] (n13)  at (-4.0,-3.0)  {13};
\node[vertex] (n14)  at (-2.0,-1.0)  {14};
\node[vertex] (n15)  at (0,-1.0)  {15};

\node[vertex] (n17)  at (2.0,0)  {17};

\node[vertex] (n18)  at (4.0,2.0)  {18};
\node[vertex] (n19)  at (2.0,-1.0)  {19};
\node[vertex] (n20)  at (2.0,-3.0)  {20};
\node[vertex] (n21)  at (0,-3.0)  {21};
\node[vertex] (n22)  at (0,-2.0)  {22};
\node[vertex] (n23)  at (-2.0,-2.0)  {23};
\node[vertex] (n24)  at (-2.0,-3.0)  {24};



\draw (n5) -- (n6) -- (n8) -- (n9) -- cycle;

\draw (n5) -- (n9);

\draw (n9) -- (n10);

\draw (n9) -- (n8) -- (n16) -- (n10) -- cycle;

\draw[dashed] (n10) -- (n17);
\draw (n16) -- (n17);

\draw[dashed] (n1) -- (n2);
\draw[dashed] (n1) -- (n3);
\draw[dashed] (n3) -- (n4);
\draw[dashed] (n4) -- (n5);
\draw[dashed] (n6) -- (n7);
\draw[dashed] (n2) -- (n6);

\draw[dashed] (n3) -- (n12);
\draw[dashed] (n4) -- (n11);
\draw[dashed] (n12) -- (n11);

\draw[dashed] (n12) -- (n13);
\draw[dashed] (n11) -- (n14);
\draw[dashed] (n14) -- (n23);
\draw[dashed] (n23) -- (n24);
\draw[dashed] (n13) -- (n24);

\draw[dashed] (n14) -- (n15);
\draw[dashed] (n15) -- (n22);
\draw[dashed] (n21) -- (n22);
\draw[dashed] (n24) -- (n21);
\draw[dashed] (n23) -- (n22);

\draw[dashed] (n17) -- (n19);
\draw[dashed] (n19) -- (n20);
\draw[dashed] (n8) -- (n18);
\draw[dashed] (n18) -- (n20);

\draw[dashed] (n11) -- (n10);
\draw[dashed] (n10) -- (n15);
\draw[dashed] (n15) -- (n19);
\draw[dashed] (n22) -- (n20);
\draw[dashed] (n21) -- (n20);
\draw[dashed] (n18) -- (n7);

\end{tikzpicture}
    \caption{The Sioux Falls network (dashed lines) and the subnetwork used in Subsection \ref{subsec:simpleexample} (solid lines). Each line represents two links, one in each direction.}
    \label{fig:fullnetwork}
\end{figure}
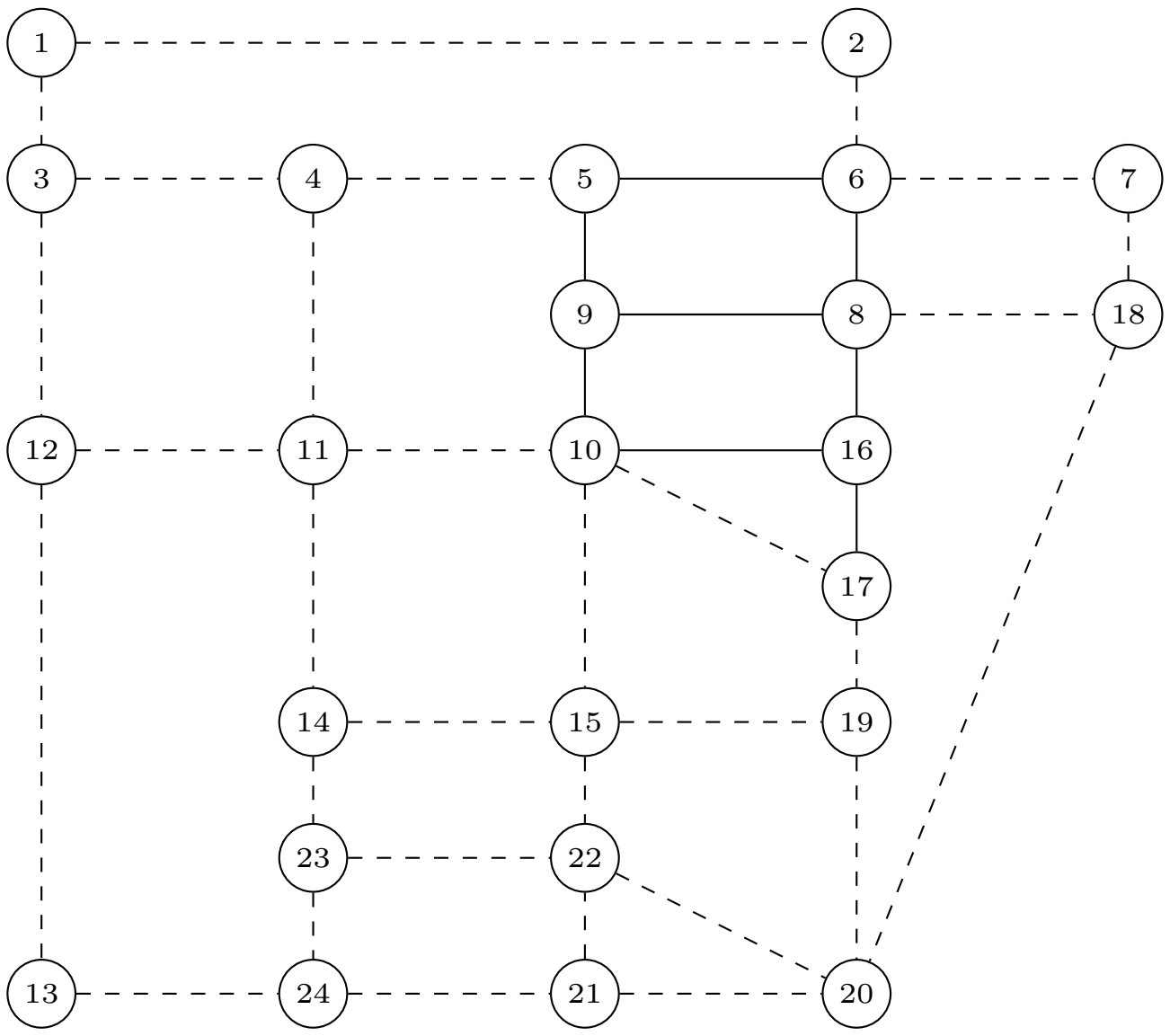

We test the proposed models on the Sioux Falls network and its subnetworks using the TNTP dataset in \cite{tntpdataset}; see Figure~\ref{fig:fullnetwork}. Unless stated otherwise, all parameters of the network are set to the baseline parameters from the TNTP dataset. Throughout, we leverage the Wardrop equilibrium in \eqref{eqn:wardrop} with the toll-enhanced BPR cost function from \eqref{eqn:bpr} and $VOT=1.0$. 

Sections~\ref{subsec:fixed_x} and~\ref{subsec:changing_x} consider two OD pairs $(4, 17)$ and $(17, 4)$. The baseline OD demand $\bar{d}$ is 4,000 from node 4 to node 17 and 4,000 from node 17 to node 4. Demand scenarios are generated using the formula $d^i = a^i \bar{d} + \epsilon^i$, where $a^i$ is a scaling factor and $\epsilon^i$ follows a normal distribution with mean zero and standard deviation $0.1 \cdot a^i \bar{d},$ truncated at $-a^i\bar{d}.$ The sensor-equipped link is $(4,5)$. The tollable links are $(4,11)$, $(11,4)$, $(5,6)$, $(5,9)$, $(6,5)$, and $(9,5)$, unless noted otherwise. To model sensor inaccuracy, sensor observations are rounded to the nearest multiple of 2,000. Table~\ref{tab:overall-setup} summarizes the common setup for Sections~\ref{subsec:fixed_x} and~\ref{subsec:changing_x}. Due to the nonconvex nature of the optimization problems involved, initializations affect the final solutions. Unless otherwise noted, for all models, we report the solutions that yield the smallest ESTT. We solve all models with Algorithm GSBO with $\beta=10^{-4}$, $\rho=10^{-6}$, $\epsilon=10^{-2}$, $\eta=10^{-3}$, $\delta=0.5$, $\gamma=0.3$, and $N_{sam}=8$. Importantly, we do not use a number of samples greater than the dimension of the decision variables, as required in GSBO. We have observed that the gradients are stable at most points and that increasing the number of gradient samples does not provide any significant computational benefit in our experiments. We also reduce the number of variables in the lower-level problem \eqref{eqn:wardrop} by only considering $w_{ijst}$ for links $(i,j)$ that belong to one of the 3 shortest paths from $s$ to $t$ under the baseline demand scenario provided that the travel time of the path is at most 20\% greater than that of the shortest path.

\begin{table}[htbp]
\centering
\small
\begin{tabularx}{\textwidth}{@{}lX@{}}
\toprule
Quantity & Value \\
\midrule
Network & Sioux Falls \\
Network size & 24 nodes and 76 directed links \\
Nonzero OD pairs & $(4,17)$, $(17,4)$ \\
Baseline OD demand & 4,000 for both $(4,17)$ and $(17,4)$ \\
Sensor links $E_o$ & $(4,5)$ \\
Tollable links & $(4,11)$, $(11,4),$ $(5,6)$, $(5,9)$, $(6,5)$, $(9,5)$ \\
Toll constraints & $0\le y_{ij}\le 10$ on tollable links \\
Sensor inaccuracy & sensor observations are rounded to the nearest multiple of 2,000 vehicles \\
CPU Model & AMD EPYC 7542/AMD EPYC 7513 \\
Number of CPU cores & 32 \\
\bottomrule
\end{tabularx}
\caption{Sioux Falls experimental setup.}
\label{tab:overall-setup}
\end{table}

\subsection{Value of Information in Adaptive Tolling}\label{subsec:fixed_x}

We study the value of information in adaptive tolling given a fixed baseline capacity, i.e., the capacity design vector $x$ is fixed throughout this subsection. We consider two cases. 

{\bf Case 1. Complete information from sensor.} We construct two demand scenarios 
$d^1 = 1.5 \bar{d} + \epsilon^1$ and $d^2 = 3.5 \bar{d} + \epsilon^2$,  
corresponding to the low and high demand scenarios, and the probabilities of the scenarios are $\alpha_1 = 0.6$ and $\alpha_2 = 0.4.$ In this setup, since each sensor observation uniquely matches a demand scenario, the information available to \ref{eqn:twostage} is {\em as informative} as the demand-scenario observation available to \ref{eqn:twostage_ideal}. 

{\bf Case 2. Partial information from sensor.} We construct six demand scenarios with 
$d^i = 1.5 \bar{d} + \epsilon^i, i=1,2,3$ and $d^i = 3.5 \bar{d} + \epsilon^i, i=4,5,6$, 
corresponding to two families of low and high demand scenarios, respectively. The probability of each scenario is given by $\alpha_i = \tfrac{1}{5}$ for $i=1,2,3$ and $\alpha_i = \tfrac{2}{15}$ for $i=4,5,6$. At the given level of sensor accuracy, the sensor information is only able to tell each scenario family apart, but not individual scenarios. This makes the sensor information {\em less informative} than full information. 

\begin{figure}[htpb]
    \centering
    \includegraphics[width=1.0\linewidth]{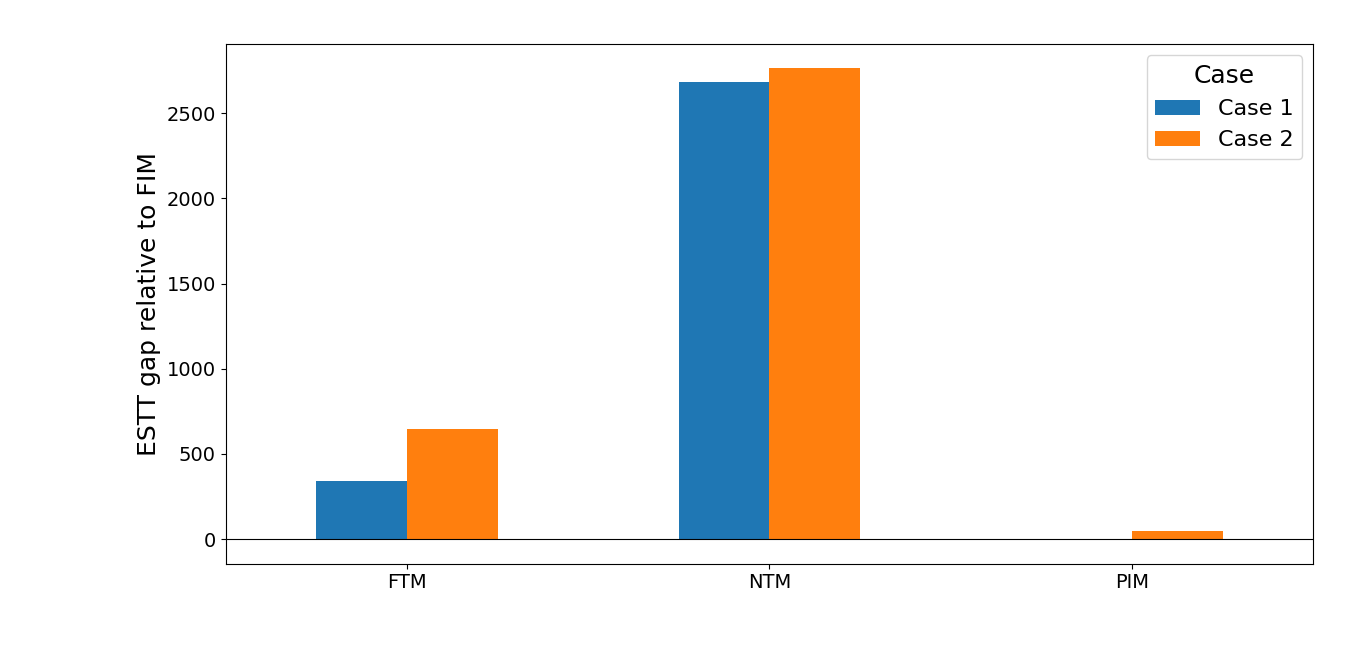}
    \caption{ESTT comparison for the two setups with fixed capacity. Performance gap relative to the full information model for each of the other models in Section \ref{sec:model}.}
    \label{fig:gaptofim1}
\end{figure}

Figure \ref{fig:gaptofim1} compares the ESTT of the no toll model \ref{eqn:baseline}, the fixed toll model \ref{eqn:twostage_fixed}, and the partial information model \ref{eqn:twostage}, as a performance gap with respect to the ESTT obtained by the full information model \ref{eqn:twostage_ideal} for these two cases. 
For Case~1, \ref{eqn:baseline} is 0.79\% above \ref{eqn:twostage_ideal}, while \ref{eqn:twostage_fixed} reduces the gap to 0.10\%. Since a sensor observation identifies the scenario, \ref{eqn:twostage} is essentially indistinguishable from \ref{eqn:twostage_ideal}; the small negative gap is a numerical artifact of the algorithm. For Case~2, the ESTT from \ref{eqn:twostage} is slightly larger than that of \ref{eqn:twostage_ideal}, indicating that full demand information may reduce ESTT as compared to partial information. The maximum congestion level, defined as the largest ratio between a link's flow and its capacity, across all links and demand scenarios, is essentially indistinguishable across models because all the demand flow travels through the most congested link. 

Table~\ref{tab:fixed-x-tolls-case1} presents the tolling decisions for Case~1. Across the models, two paths have nonzero flows: $4 \to 5 \to 6 \to 8 \to 16 \to 17$ and $4 \to 5 \to 9 \to 10 \to 16 \to 17.$ For the sake of discussion, we focus on the two tolled links $(5,6)$ for path 1 and $(5,9)$ for path 2, both serving OD pair $(4,17)$. Both \ref{eqn:twostage_ideal} and \ref{eqn:twostage} impose higher tolls on link $(5,6)$ compared to $(5,9)$ in both demand scenarios, with a larger difference in the high demand scenario. Path 1 is more congested than path 2, and increased demand worsens congestion, prompting a higher toll to further divert traffic. \ref{eqn:twostage_fixed} balances the tolls for two scenarios and favors the high-demand scenario due to its larger contribution to the ESTT. 

\begin{table}[htbp]
\centering
\small
\begin{tabular}{@{}llrr@{}}
\toprule
Model & Scenario/observation & Toll on $(5,6)$ & Toll on $(5,9)$ \\
\midrule
\ref{eqn:twostage_fixed}
& shared
& 5.7
& 4.1 \\
\addlinespace
\ref{eqn:twostage_ideal}
& low demand scenario
& 5.5
& 4.8 \\
\ref{eqn:twostage_ideal}
& high demand scenario
& 6.2
& 4.1 \\
\addlinespace
\ref{eqn:twostage}
& low-flow observation
& 5.7
& 5.2 \\
\ref{eqn:twostage}
& high-flow observation
& 7.0
& 5.0 \\
\bottomrule
\end{tabular}
\caption{Tolling decisions for selected tolled links in Case~1 with fixed capacity.}
\label{tab:fixed-x-tolls-case1}
\end{table}

Table~\ref{tab:fixed-x-tolls-case2} presents the tolling decisions for Case~2. \ref{eqn:twostage_ideal} sets a separate toll for each individual scenario, and we report the range. The same two paths have nonzero flows: $4 \to 5 \to 6 \to 8 \to 16 \to 17$ and $4 \to 5 \to 9 \to 10 \to 16 \to 17.$ In this experiment, link $(5,6)$ is tollable on path 1, and link $(9,10)$ is tollable on path 2. \ref{eqn:twostage} produces a larger difference than \ref{eqn:twostage_ideal} between the tolls on $(5,6)$ and $(9,10),$ suggesting that more traffic is diverted from path 1 than the optimal level suggested by \ref{eqn:twostage_ideal}. This explains the difference in ESTT between the two models. 

\begin{table}[htbp]
\centering
\small
\begin{tabular}{@{}llrr@{}}
\toprule
Model & Scenario/observation & Toll on $(5,6)$ & Toll on $(9,10)$ \\
\midrule
\ref{eqn:twostage_fixed}
& shared
& 8.3
& 7.4 \\
\addlinespace
\ref{eqn:twostage_ideal}
& low demand scenarios
& [0.8 -- 0.9]
& [0.4 -- 0.5] \\
\ref{eqn:twostage_ideal}
& high demand scenarios
& [1.8 -- 1.9]
& [0.0 -- 0.0] \\
\addlinespace
\ref{eqn:twostage}
& low-flow observation
& 2.9
& 2.2 \\
\ref{eqn:twostage}
& high-flow observation
& 6.6
& 4.5 \\
\bottomrule
\end{tabular}
\caption{Tolling decisions for selected tolled links in Case~2 with fixed capacity.}
\label{tab:fixed-x-tolls-case2}
\end{table}

\subsection{Value of Information in Joint Optimization of Capacity Decisions and Tolls}\label{subsec:changing_x}

We study the value of information when the capacity decisions are optimized together with the real-time tolling decisions. The tollable links in this subsection are $(4,11)$, $(11,4),$ $(5,6)$, $(9,10)$, $(6,5)$, and $(10,9).$ The capacity-control links are $(16,17),$ $(17,16),$ $(10,16),$ $(16,10),$ $(8,16),$ and $(16,8).$ The vector of capacity decisions $x$ is constrained by $0.5\le x_{ij}\le 1.5$ and $\sum_{(i,j)} x_{ij} \leq 7.2$, where the sum is over all links with controllable capacity. The constraints allow us to explore the trade-off between increasing capacity at different locations. We use 60 randomly generated reference decisions $x$ and parameter $h=0.15$ to construct the probability functions as discussed in Section~\ref{subsec:prob}.

\begin{figure}[htpb]
    \centering
    \includegraphics[width=1.0\linewidth]{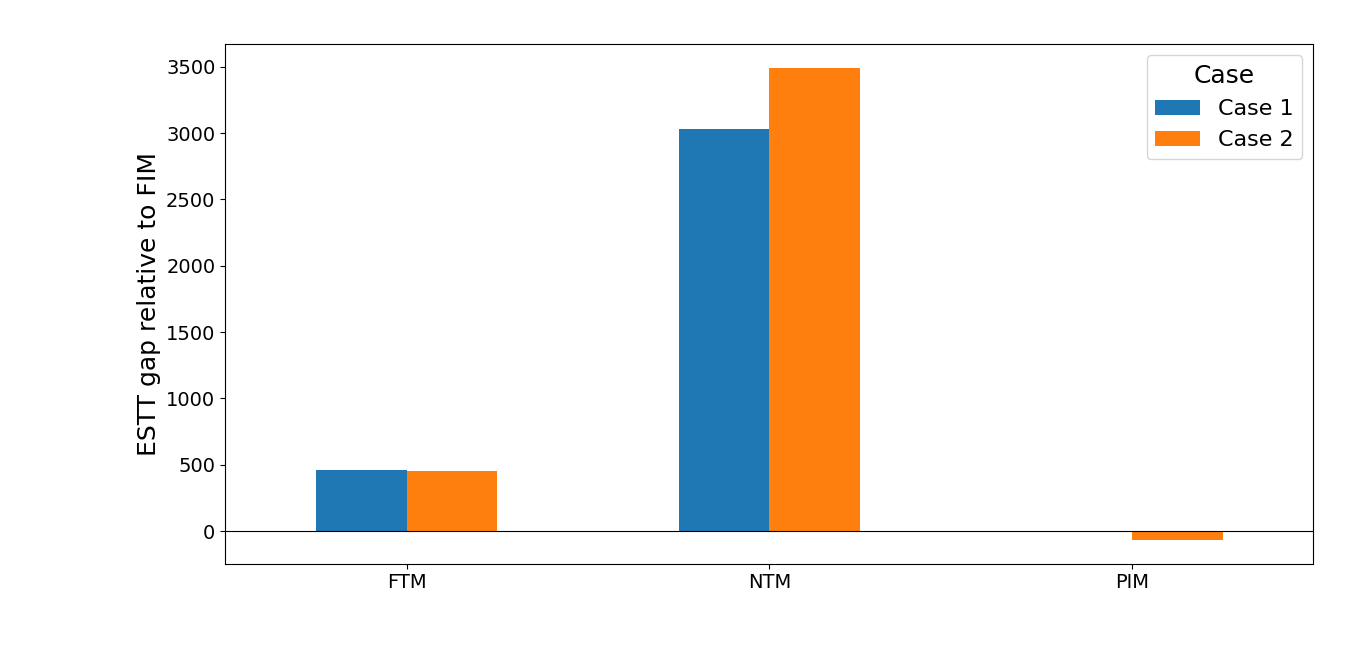}
    \caption{ESTT comparison for the two setups with controllable capacity. Performance gap relative to the full information model for each of the other models in Section \ref{sec:model}.}
    \label{fig:gaptofim2}
\end{figure}

We again consider two cases of demand as in Section~\ref{subsec:fixed_x}. Figure~\ref{fig:gaptofim2} gives the ESTT comparison as a performance gap to the full information model \ref{eqn:twostage_ideal}. Similar to what we have seen in Figure~\ref{fig:gaptofim1} for the fixed capacity experiments, \ref{eqn:twostage_fixed} achieves a significantly lower ESTT than \ref{eqn:baseline}, and \ref{eqn:twostage_ideal} improves this further. \ref{eqn:twostage} is able to match the performance of \ref{eqn:twostage_ideal} in both cases, indicating that it may be sufficient to distinguish between the low and high demand scenarios to produce a good adaptive tolling plan.

We analyze the capacity decisions and tolls together for this experiment. For simplicity, we only present the capacity decisions and tolling for OD pair $(4,17).$ Three paths have nonzero flows: $4 \to 5 \to 6 \to 8 \to 16 \to 17,$ $4 \to 5 \to 9 \to 10 \to 16 \to 17,$ and $4 \to 11 \to 14 \to 15 \to 19 \to 17.$ To simplify our analysis, we focus only on three capacity-control links and three tolled links. Table~\ref{tab:x-case1} shows that in Case~1, all four models' optimal capacity decisions include maximizing the capacity of link $(16,17)$ as it is the most congested link in the network and carries the most flow. \ref{eqn:baseline} allocates more capacity to link $(8,16)$ and less capacity to link $(10,16)$ compared to the other three models. As we see in Table~\ref{tab:changing-x-tolls-case1}, the toll on link $(5,6)$ is higher than the toll on link $(9,10)$ for \ref{eqn:twostage_fixed}, \ref{eqn:twostage_ideal}, and \ref{eqn:twostage}, meaning tolling pushes traffic from path 1 to path 2. As $(10,16)$ is on path 2, it is advantageous to expand the capacity so that path 2 remains at a low congestion level, benefiting the overall ESTT. 

\begin{table}[htbp]
\centering
\small
\begin{tabular}{@{}lrrr@{}}
\toprule
Model & $x_{16,17}$ (on path 1 \& 2) & $x_{10,16}$ (on path 2) & $x_{8,16}$ (on path 1) \\
\midrule
\ref{eqn:twostage_ideal} & 1.50 & 1.22 & 0.89 \\
\ref{eqn:baseline} & 1.50 & 1.10 & 1.00 \\
\ref{eqn:twostage_fixed} & 1.50 & 1.19 & 0.91 \\
\ref{eqn:twostage} & 1.50 & 1.22 & 0.89 \\
\bottomrule
\end{tabular}
\caption{Capacity decisions on selected links for Case~1 with controllable capacity.}
\label{tab:x-case1}
\end{table}

\begin{table}[htbp]
\centering
\small
\begin{tabular}{@{}llrrr@{}}
\toprule
Model & Scenario/observation & Toll on $(5,6)$   & Toll on $(9,10)$  & Toll on $(4,11)$ \\
\midrule
\ref{eqn:twostage_fixed}
& shared
& 2.3
& 1.2
& 0.0\\
\addlinespace
\ref{eqn:twostage_ideal}
& low demand scenario
& 2.7
& 1.7
& 0.6 \\
\ref{eqn:twostage_ideal}
& high demand scenario
& 3.1
& 1.8
& 0.6 \\
\addlinespace
\ref{eqn:twostage}
& low-flow observation
& 2.7
& 1.7
& 0.6 \\
\ref{eqn:twostage}
& high-flow observation
& 3.1
& 2.4
& 0.6 \\
\bottomrule
\end{tabular}
\caption{Tolling decisions for selected tolled links in Case~1 with controllable capacity.}
\label{tab:changing-x-tolls-case1}
\end{table}

For Case~2, due to tolling, a large amount of flow travels through path 3, making link $(16,17)$ less congested, so the link's capacity is not increased to its upper bound. Since less flow uses link $(10,16),$ and there is barely any congestion on link $(10,16),$ its capacity is reduced to its lower bound. As seen in Table~\ref{tab:x-case2}, in this experiment, the capacity decisions for the four models are close. 

\begin{table}[htbp]
\centering
\small
\begin{tabular}{@{}lrrr@{}}
\toprule
Model & $x_{16,17}$ (on path 1 \& 2) & $x_{10,16}$ (on path 2) & $x_{8,16}$ (on path 1) \\
\midrule
\ref{eqn:twostage_ideal} & 1.13 & 0.50 & 1.46 \\
\ref{eqn:baseline} & 1.20 & 0.50 & 1.50 \\
\ref{eqn:twostage_fixed} & 1.19 & 0.50 & 1.42 \\
\ref{eqn:twostage} & 1.20 & 0.50 & 1.46 \\
\bottomrule
\end{tabular}
\caption{Capacity decisions on selected links for Case~2 with controllable capacity.}
\label{tab:x-case2}
\end{table}

Now let us examine the tolling strategies recommended in the two cases shown in Tables~\ref{tab:changing-x-tolls-case1} and~\ref{tab:changing-x-tolls-case2}. In Case 1, the tolls under \ref{eqn:twostage} are close to those under \ref{eqn:twostage_ideal}. This suggests that the observations provide enough information to effectively distinguish the underlying demand state. Consequently, the adaptive tolling policy under partial information can closely mimic the full-information policy. In Case 2, under \ref{eqn:twostage_ideal}, the optimal tolls exhibit relatively little variation within each demand class. However, the tolls selected by \ref{eqn:twostage} are much more dispersed; some of these tolls fall well outside the ranges observed under full information. This indicates that the sensor observation does not uniquely identify the realized demand scenario. Instead, each observation corresponds to a posterior belief over multiple scenarios, and the optimal tolls are chosen to hedge against this remaining uncertainty.  

\begin{table}[htbp]
\centering
\small
\begin{tabular}{@{}llrrr@{}}
\toprule
Model & Scenario/observation & Toll on $(5,6)$   & Toll on $(9,10)$  & Toll on $(4,11)$ \\
\midrule
\ref{eqn:twostage_fixed}
& shared
& 2.8
& 1.5
& 1.0\\
\addlinespace
\ref{eqn:twostage_ideal}
& low demand scenarios
& [2.8 -- 2.8]
& [1.4 -- 1.5]
& [1.0 -- 1.2] \\
\ref{eqn:twostage_ideal}
& high demand scenarios
& [3.1 -- 3.2]
& [1.4 -- 1.5]
& [0.6 -- 0.6] \\
\addlinespace
\ref{eqn:twostage}
& sensor observation $\xi = 6{,}000$
& 4.0
& 2.8
& 2.5 \\
\ref{eqn:twostage}
& sensor observation $\xi = 12{,}000$
& 3.6
& 1.8
& 1.0 \\
\ref{eqn:twostage}
& sensor observation $\xi = 14{,}000$ 
& 1.8
& 1.0
& 1.1 \\
\bottomrule
\end{tabular}
\caption{Tolling decisions for selected tolled links in Case~2 with controllable capacity.}
\label{tab:changing-x-tolls-case2}
\end{table}

Overall, the experiments yield several important insights. First, there is a clear value of explicitly integrating adaptive operational capabilities into long-term infrastructure planning, evidenced by the consistent performance gap between NTM and FIM. Second, the value of adaptive traffic management depends not only on the availability of real-time information but also on its informativeness, namely its ability to discriminate among relevant demand scenarios. More informative observations enable decision makers to better infer the realized demand state and therefore more closely approximate the full-information solution. Third, informativeness should not be viewed as an all-or-nothing property. Even in situations where the observations are insufficient to distinguish among demand scenarios, PIM can hedge against the remaining uncertainty by considering a posterior belief over multiple scenarios. As evidenced by the resulting ESTT values, this capability still enables PIM to achieve satisfactory performance.    

\subsection{Computational Performance}\label{subsec:comp}

We demonstrate the computational performance of Algorithm GSBO on the Sioux Falls network with different numbers of OD pairs. We run \ref{eqn:twostage_fixed} and \ref{eqn:twostage} on 12, 56, 90, 234, 286, 356, 438, and finally all 528 OD pairs. Besides the baseline demand $\bar{d}$, we construct 4 additional demand scenarios $d^i = \bar{d} + \epsilon^i, i = 1,2,3,4,$ where $\epsilon^i$ follows a normal distribution with mean zero and standard deviation $0.1\bar{d},$ truncated at $-\bar{d}.$ For every size of the problem considered, two links are randomly chosen to have sensors, four links are randomly chosen to have controllable capacity, and 4 links are randomly chosen to be tollable. Every model is solved with four random initializations, and 20 randomly generated reference decisions are used to construct the probability functions in Section~\ref{subsec:prob}. The vector of capacity decisions $x$ is constrained by $0.8 \leq x_{ij} \leq 1.2$ and $\sum_{(i,j)} x_{ij} \leq 4.4,$ where the sum is over all the capacity-control links. Tolls are constrained by $0 \leq y_{ij} \leq 10$ on tollable links. We consider the lower-level variable $w_{ijst}$ only for links $(i,j)$ that belong to one of the three shortest paths from $s$ to $t$ under the baseline demand scenario, provided that the path travel time does not exceed the shortest path travel time by more than 50\%. Sensor observations are rounded to the nearest multiple of $2,000.$ The maximum number of upper-level iterations is 10. 

The number of upper-level variables for \ref{eqn:twostage} is the sum of the dimension of the capacity decision $x$ and the dimension of $y= (y_\xi, \xi \in \Xi),$ which depends on the total number of sensor observations considered. Tables~\ref{tab:runtime-size} and~\ref{tab:runtime} show that for small size problems, \ref{eqn:twostage}'s speed can be comparable to solving \ref{eqn:twostage_fixed}. A significant portion of the total runtime in solving PIM is devoted to solving a large number of lower-level problems, so it would be advantageous for the scalability of \ref{eqn:twostage} to develop more efficient algorithms for the lower-level problems. As the problem size increases, the computational time grows by approximately a factor of 1.5--3, which is consistent with the quadratic growth rate reported in Section \ref{sec:algorithm}.  Note that the number of upper-level iterations does not increase dramatically when comparing PIM with FTM. This suggests that incorporating partial-information recourse does not substantially affect the convergence behavior of the upper-level design algorithm.

\begin{table}[htbp]
\centering
\small
\begin{tabular}{@{}lrrr@{}}
\toprule
Model & Number of OD pairs & Number of upper-level variables & Number of lower-level variables \\
\midrule
\ref{eqn:twostage_fixed}
& 12
& 8
& 116 \\
\ref{eqn:twostage}
& 12
& 16
& 116 \\
\addlinespace
\ref{eqn:twostage_fixed}
& 56
& 8
& 378 \\
\ref{eqn:twostage}
& 56
& 24
& 378 \\
\addlinespace
\ref{eqn:twostage_fixed}
& 90
& 8
& 598 \\
\ref{eqn:twostage}
& 90
& 8
& 598 \\
\addlinespace
\ref{eqn:twostage_fixed}
& 234
& 8
& 1510 \\
\ref{eqn:twostage}
& 234
& 12
& 1510 \\
\addlinespace
\ref{eqn:twostage_fixed}
& 286
& 8
& 1821 \\
\ref{eqn:twostage}
& 286
& 8
& 1821 \\
\addlinespace
\ref{eqn:twostage_fixed}
& 356
& 8
& 2326 \\
\ref{eqn:twostage}
& 356
& 12
& 2326 \\
\addlinespace
\ref{eqn:twostage_fixed}
& 438
& 8
& 2946 \\
\ref{eqn:twostage}
& 438
& 12
& 2946 \\
\addlinespace
\ref{eqn:twostage_fixed}
& 528
& 8
& 3546 \\
\ref{eqn:twostage}
& 528
& 8
& 3546 \\
\bottomrule
\end{tabular}
\caption{Problem sizes of the experiments in Subsection \ref{subsec:comp}.}
\label{tab:runtime-size}
\end{table}

\begin{table}[htbp]
\centering
\small
\begin{tabular}{@{}lrrrrr@{}}
\toprule
Model & No. of OD pairs & Total runtime (s) & No. of UL iterations & Lower-level runtime (s) & No. of LL solves \\
\midrule
\ref{eqn:twostage_fixed}
& 12
& [4 -- 5]
& [1 -- 1]
& [1 -- 1] 
& [15 -- 15] \\
\ref{eqn:twostage}
& 12
& [7 -- 8]
& [1 -- 1]
& [2 -- 2] 
& [45 -- 45] \\
\addlinespace
\ref{eqn:twostage_fixed}
& 56
& [13 -- 14]
& [2 -- 2]
& [3 -- 3] 
& [25 -- 25] \\
\ref{eqn:twostage}
& 56
& [25 -- 38]
& [2 -- 3]
& [8 -- 12] 
& [75 -- 105] \\
\addlinespace
\ref{eqn:twostage_fixed}
& 90
& [18 -- 25]
& [2 -- 3]
& [4 -- 6] 
& [25 -- 35] \\
\ref{eqn:twostage}
& 90
& [27 -- 51]
& [2 -- 4]
& [9 -- 15] 
& [50 -- 90] \\
\addlinespace
\ref{eqn:twostage_fixed}
& 234
& [100 -- 114]
& [4 -- 4]
& [56 -- 68] 
& [105 -- 120] \\
\ref{eqn:twostage}
& 234
& [124 -- 352]
& [4 -- 6]
& [54 -- 216] 
& [90 -- 390] \\
\addlinespace
\ref{eqn:twostage_fixed}
& 286
& [230 -- 358]
& [5 -- 9]
& [151 -- 214] 
& [140 -- 200] \\
\ref{eqn:twostage}
& 286
& [406 -- 698]
& [7 -- 10]
& [237 -- 455] 
& [220 -- 420] \\
\addlinespace
\ref{eqn:twostage_fixed}
& 356
& [63 -- 323]
& [2 -- 6]
& [29 -- 223] 
& [25 -- 195] \\
\ref{eqn:twostage}
& 356
& [329 -- 455]
& [3 -- 5]
& [252 -- 325] 
& [210 -- 290] \\
\addlinespace
\ref{eqn:twostage_fixed}
& 438
& [139 -- 225]
& [3 -- 5]
& [86 -- 138] 
& [80 -- 125] \\
\ref{eqn:twostage}
& 438
& [325 -- 548]
& [4 -- 6]
& [219 -- 380] 
& [200 -- 350] \\
\addlinespace
\ref{eqn:twostage_fixed}
& 528
& [370 -- 530]
& [7 -- 8]
& [222 -- 358] 
& [150 -- 240] \\
\ref{eqn:twostage}
& 528
& [313 -- 418]
& [6 -- 7]
& [186 -- 266] 
& [125 -- 180] \\
\bottomrule
\end{tabular}
\caption{Runtime for the experiments in Subsection \ref{subsec:comp}.}
\label{tab:runtime}
\end{table}

\section{Conclusions}\label{sec:conclusions}
This paper introduces a partial-information framework for continuous network design that explicitly accounts for the information available to real-time traffic management decisions. By integrating infrastructure design, adaptive traffic management, and realistic information structures within a unified optimization framework, the proposed model extends traditional network design formulations that assume either fixed operational policies or full observability of uncertainty.

The computational results demonstrate the importance of accounting for future adaptive operations during infrastructure planning and highlight the role of information quality in determining the value of adaptive traffic management. 
 An interesting lesson learned from this work is that the effectiveness of partial information should be evaluated in terms of how much uncertainty it eliminates rather than whether it perfectly reveals the realized scenario. Even when observations cannot uniquely distinguish among demand scenarios, they can still substantially narrow the set of plausible outcomes. By conditioning decisions on the resulting posterior beliefs, adaptive traffic management can effectively hedge against residual uncertainty and capture much of the value of full information.

Several directions for future research remain. From a theoretical viewpoint, a worthy future research direction would be to characterize and quantify information richness from the perspective of uncertainty reduction. Along that direction, an immediate extension of the current work can be the joint optimization of infrastructure design, traffic management policies, and sensor placement decisions. From a computational perspective, future work could focus on improving the efficiency of lower-level computations, which account for a substantial portion of the overall solution time. In particular, the development of parallel algorithms for scenario-specific subproblems, together with warm-start strategies that exploit similarities across related scenarios, could significantly reduce computational effort. From a practical perspective, the results suggest that investments in sensing and monitoring technologies can enhance the value of adaptive traffic management and should be considered jointly with infrastructure planning decisions. In this regard, a natural next step is to quantify the system-wide value of investments in sensing technologies and assess how improved information can translate into better operational and infrastructure decisions.  

A more philosophical interpretation of the lessons learned from this work is that information should be viewed as a strategic resource in transportation systems. Therefore, it is important to view infrastructure design, traffic management, and information acquisition and utilization as interconnected components of a unified decision-making problem. 

\medskip

\noindent {\bf Acknowledgements.} This work is supported in part by the National Science Foundation under grant CMMI-2432336/CMMI-2432337.

\bibliographystyle{plain}
\bibliography{refs}

\end{document}

%% file: mac.tex
\usepackage{theorem}
\usepackage{enumerate}
\usepackage{array}
\usepackage[reqno]{amsmath}
\usepackage{amssymb}
\usepackage{mathtools}
\usepackage{latexsym}
\usepackage{makeidx}
\usepackage{fancybox}
\input epsf.sty
\usepackage[dvips]{graphicx,color}
\usepackage{showlabels}
\usepackage{subcaption}
\usepackage[dvipsnames]{xcolor}
\usepackage[normalem]{ulem}
\usepackage{algorithm}
\usepackage{algpseudocode}
\usepackage{natbib}

\theoremstyle{change}
\newtheorem{proclaim}{PROCLAIM}[section]
\newtheorem{theorem}[proclaim]{Theorem}

\newtheorem{proposition}[proclaim]{Proposition}

\newtheorem{assumption}[proclaim]{Assumption}

\numberwithin{equation}{section}

\outer\def\proclaim #1. #2\par{\medbreak \noindent{\bf#1.\enspace}{\sl#2}\par
  \ifdim\lastskip<\medskipamount
  \removelastskip\penalty55\medskip\fi}
\def\state #1. { \noindent{\bf#1.\enspace}}
\def\algo #1. { \noindent{\bf#1.\enspace}}

\DeclareMathOperator*{\argmin}{argmin}

\newcommand{\comp}{\,{\raise 1pt \hbox{$\scriptstyle\circ$}}\,}

\newcommand{\reals}{\mathbb{R}}

\newcommand{\natnums}{{{\rm l} \kern -.13em {\rm N} }}
\newcommand{\nats}{\mathbb{N}}
\newcommand{\snats}{{I\kern -.29em N}}
\newcommand{\rats}{{Q\kern -.64em \raise 1pt \hbox{$\scriptstyle |$}\;\,}}
\newcommand{\srats}
	{{Q\kern -.56em \raise 1.2pt \hbox{$\scriptscriptstyle /$}\,}}
\newcommand{\ints}{Z\kern -.46em Z}
\newcommand{\ball}{\mathbb{B}}
\newcommand{\pluss}{\hskip1pt \raise1pt\vbox{\hrule width6pt \vskip1pt \hrule
                    width6pt} \kern-4pt{\lower1pt\hbox{\vrule height6pt
		    \kern1pt\vrule height6pt}}\hskip5pt}
\newcommand{\eop}
	{\hfill{$\vcenter{\hrule height1pt \hbox{\vrule width1pt height5pt
   	 \kern5pt \vrule width1pt} \hrule height1pt}$} \medskip}

\newcommand{\setd}{{ d \kern -.15em l}}
\newcommand{\hatsetd}{ d \hat{\kern -.15em l }}

\renewcommand{\epsilon}{\varepsilon}
\renewcommand{\phi}{\varphi}

\newcommand{\lset}{\big\lbrace}

\newcommand{\rset}{\big\rbrace}

\newcommand{\tto}{\;{\lower 1pt \hbox{$\rightarrow$}}\kern -12pt
           \hbox{\raise 2.5pt \hbox{$\rightarrow$}}\;}
\newcommand{\overto}[1]{\,{\raise 0pt\hbox{$\rightarrow$}}\kern -9pt
     \hbox{\lower 3pt \hbox{$\scriptscriptstyle#1$}}\hskip6pt}
\newcommand{\underto}[1]{\,{\lower 1pt\hbox{$\rightarrow$}}\kern -9pt
     \hbox{\raise 4pt \hbox{$\,\scriptscriptstyle#1$}}\hskip7pt}
\newcommand{\bigoverto}[1]{{\raise 0pt\hbox{$\,\longrightarrow$}}\kern -16pt
     \hbox{\lower 3pt \hbox{$\scriptscriptstyle#1$}}\hskip4pt}
\newcommand{\bigunderto}[1]{\,{\lower 1pt\hbox{$\longrightarrow$}}\kern -16pt
     \hbox{\raise 4pt \hbox{$\,\scriptscriptstyle#1$}}\hskip6pt}
\newcommand{\bigbigto}[2]{\,{\raise 0pt\hbox{$\,\longrightarrow$}}\kern -16pt
     \hbox{\lower 3pt \hbox{$\scriptscriptstyle#2$}}\kern -10pt
     \hbox{\raise 4pt \hbox{$\,\scriptscriptstyle#1$}}\hskip7pt}
\newcommand{\downto}{{\raise 1pt \hbox{$\scriptscriptstyle \,\searrow\,$}}}
\newcommand{\upto}{{\raise 1pt \hbox{$\scriptscriptstyle \,\nearrow\,$}}}

\newcommand{\notimply}
	{\quad\hbox{$\Longrightarrow \kern -14pt {/}$}\hskip6pt\quad}

\newcommand{\lto}{\,{\lower 1pt\hbox{$\rightarrow$}}\kern -10pt
     \hbox{\raise 4pt \hbox{$\, \scriptstyle l$}}\hskip7pt}
\newcommand{\eto}{\,{\lower 1pt\hbox{$\rightarrow$}}\kern -10pt
     \hbox{\raise 4pt \hbox{$\, \scriptstyle e$}}\hskip7pt}
\newcommand{\hto}{\,{\lower 1pt\hbox{$\rightarrow$}}\kern -11pt
     \hbox{\raise 4pt \hbox{$\, \scriptstyle h$}}\hskip7pt}
\newcommand{\pto}{\,{\lower 1pt\hbox{$\rightarrow$}}\kern -11pt
     \hbox{\raise 4.5pt \hbox{$\, \scriptstyle p$}}\hskip7pt}
\newcommand{\cto}{\,{\lower 1pt\hbox{$\rightarrow$}}\kern -11pt
     \hbox{\raise 4pt \hbox{$\, \scriptstyle c$}}\hskip7pt}
\newcommand{\gto}{\,{\lower 1pt\hbox{$\rightarrow$}}\kern -11pt
     \hbox{\raise 4.5pt \hbox{$\, \scriptstyle g$}}\hskip7pt}
\newcommand{\sto}{\,{\lower 1pt\hbox{$\rightarrow$}}\kern -10pt
     \hbox{\raise 4pt \hbox{$\, \scriptstyle s$}}\hskip7pt}
\newcommand{\awto}{\,{\lower 1pt\hbox{$\rightarrow$}}\kern -15pt
     \hbox{\raise 4pt \hbox{$\, \scriptstyle aw$}}\hskip7pt}
\def\Nto{\,{\raise 1pt\hbox{$\rightarrow$}}\kern -13pt
     \hbox{\lower 3pt \hbox{$\, \scriptstyle N$}}\hskip7pt}
\def\Cto{\,{\raise 1pt\hbox{$\rightarrow$}}\kern -14pt
     \hbox{\lower 3pt \hbox{$\, \scriptstyle C$}}\hskip7pt}
\def\fto{\,{\raise 1pt\hbox{$\rightarrow$}}\kern -14pt
     \hbox{\lower 3pt \hbox{$\, \scriptstyle f$}}\hskip7pt}

\newcommand{\low}[1]{{\lower1pt \hbox{$\scriptstyle #1$}}}
\newcommand{\loww}[1]{{\lower2pt \hbox{$\scriptstyle #1$}}}
\newcommand{\high}[1]{{\raise1pt \hbox{$\scriptstyle #1$}}}

\newcommand{\nnmin}{\mathop{\rm minimize}}

\newcommand{\bfone}{\mbox{\boldmath $1$}}

\newcommand{\lwdy}[2]{\mathrel{\mathop
        {\raisebox{0.1ex}{\null$#1$}}{\hbox{\kern -1.0em
	{\raisebox{-0.8ex}{$\scriptstyle{\;\to #2}$}}}}}}
\newcommand{\lwwdy}[2]{\mathrel{\mathop
        {\raisebox{0.2ex}{\null$#1$}}{\hbox{\kern -1.0em
	{\raisebox{-1.1ex}{$\scriptstyle{\;\to #2}$}}}}}}
\newcommand{\slwdy}[2]{\scriptsize{{\mathrel{\mathop
        {\raisebox{0.1ex}{\null$#1$}}{\hbox{\kern -1.0em
	{\raisebox{-0.8ex}{$\scriptstyle{\;\to #2}$}}}}}}}}
\newcommand{\slwwdy}[2]{\scriptsize{{\mathrel{\mathop
        {\raisebox{0.2ex}{\null$#1$}}{\hbox{\kern -1.0em
	{\raisebox{-1.1ex}{$\scriptstyle{\;\to #2}$}}}}}}}}

\definecolor{lightgray}{gray}{0.75}
\definecolor{myred}{rgb}{0.55,0,0}
\definecolor{myblue}{rgb}{0,0,0.5} 
\definecolor{mygreen}{rgb}{0,0.5,0} 
\definecolor{purple}{rgb}{0.5,0,0.5} 
\definecolor{turq}{rgb}{0,0.805,0.816} 
\definecolor{maroon}{rgb}{0.51,0,0}
\definecolor{MAROON}{rgb}{0.51,0,0}
\definecolor{redor}{rgb}{0.78,0.078,0.078}
\definecolor{dgreen}{rgb}{0,0.3,0}

\newcommand{\bcdot}{\,{\raise .2ex \hbox{$\centerdot$}}\,}

